\documentclass[11pt,reqno]{amsart}
\usepackage[a4paper,margin=30mm]{geometry}
\usepackage{amsmath,amssymb,mathtools}
\usepackage{microtype,booktabs}
\usepackage[colorlinks=true,linkcolor=blue,citecolor=blue,urlcolor=blue]{hyperref}
\hypersetup{
  pdfauthor={Jie Fu, Shihao Wang, Zhiwei Zheng},
  bookmarksdepth=1,
  pdftitle={Hyperkahler Sixfolds with b2=23 Are of K3[3] Type},
  pdfsubject={Deformation classification of irreducible holomorphic symplectic sixfolds},
  pdfkeywords={Hyperkahler manifolds, Betti vector, Lagrangian fibrations, parabolic cohomology, genus-three Jacobians}
}

\newtheorem{theorem}{Theorem}[section]
\newtheorem{proposition}[theorem]{Proposition}
\newtheorem{lemma}[theorem]{Lemma}

\theoremstyle{definition}

\theoremstyle{remark}

\numberwithin{equation}{section}

\newcommand{\C}{\mathbb{C}}
\newcommand{\Q}{\mathbb{Q}}
\newcommand{\Z}{\mathbb{Z}}
\newcommand{\PP}{\mathbb{P}}
\newcommand{\F}{\mathbb{F}}
\newcommand{\OO}{\mathcal{O}}
\newcommand{\SH}{\mathrm{SH}}

\DeclareMathOperator{\td}{td}
\DeclareMathOperator{\Sym}{Sym}
\DeclareMathOperator{\Pic}{Pic}
\DeclareMathOperator{\NS}{NS}
\DeclareMathOperator{\Br}{Br}
\DeclareMathOperator{\Sha}{Sha}
\DeclareMathOperator{\rk}{rk}
\DeclareMathOperator{\ord}{ord}
\DeclareMathOperator{\divis}{div}
\DeclareMathOperator{\Spec}{Spec}

\title{Hyperk\"ahler Sixfolds with $b_2=23$ Are of $K3^{[3]}$ Type}
\author{Jie Fu}
\address{Jie Fu, Qiuzhen College, Tsinghua University, Beijing, China}
\email{fu-j21@mails.tsinghua.edu.cn}
\author{Shihao Wang}
\address{Shihao Wang, Qiuzhen College, Tsinghua University, Beijing, China}
\email{wangshihao25@mails.tsinghua.edu.cn}
\author{Zhiwei Zheng}
\address{Zhiwei Zheng, Yau Mathematical Sciences Center, Tsinghua University, Beijing, China}
\email{zhengzhiwei@mail.tsinghua.edu.cn}
\date{}

\begin{document}

\begin{abstract}
We prove that a smooth compact irreducible hyperk\"ahler manifold of dimension six with $b_2=23$ must be of $K3^{[3]}$ type.
\end{abstract}

\maketitle

\tableofcontents

\section{Introduction}\label{sec:introduction}

A compact K\"ahler manifold $X$ is called a \emph{smooth compact irreducible hyperk\"ahler manifold} (or IHS manifold for short) if it is simply connected and $H^0(X,\Omega_X^2)$ is spanned by an everywhere nondegenerate holomorphic two-form. We write $b_j(X)=\dim_{\Q}H^j(X,\Q)$. In complex dimension two, every IHS manifold is a K3 surface and has $b_2=22$.

In each complex dimension $2n\ge4$, Beauville~\cite{Beauville83} constructed two deformation types of IHS manifolds, represented by the Hilbert scheme $S^{[n]}$ of $n$ points on a K3 surface $S$, with $b_2=23$, and the generalized Kummer variety $\mathrm{Kum}_n$, with $b_2=7$. O'Grady's examples in dimensions six and ten have $b_2=8$ and $24$, respectively.

In dimension four, Guan~\cite[Main Theorem]{Guan} proved that $b_2(X)\le23$ and that equality determines the complete Betti vector of $X$. More recently, Fu, Wang, and Zheng~\cite[Theorem~1.1]{Fourfold} proved that every IHS fourfold with $b_2(X)=23$ is of $K3^{[2]}$ type, answering a question of Beauville~\cite[Question~4]{Beauville}. Their proof applies the intersection criterion of Debarre, Huybrechts, Macr\`i, and Voisin~\cite[Theorem~1.5]{DHMV}.

In dimension six, the Hilbert cube, the generalized Kummer sixfold, and O'Grady's sixfold are the only known deformation types. For an IHS sixfold $X$, Fu, Wang, Wang, and Zheng~\cite[Theorems~1.1 and~1.2]{FWWZSixfold} proved that
\begin{equation*}
  3 \le b_2(X) \le 23,
\end{equation*}
and that the extremal case $b_2(X)=23$ forces all odd Betti numbers to vanish. If, in addition, $c_2(X)$ lies in the subalgebra of $H^*(X,\Q)$ generated by $H^2(X,\Q)$, then $X$ has the complete Betti vector of $S^{[3]}$ by~\cite[Theorem~1.3]{FWWZSixfold}, namely
\begin{equation*}
  (b_0,\ldots,b_{12})=(1,0,23,0,299,0,2554,0,299,0,23,0,1).
\end{equation*}

In this paper, we prove the six-dimensional analogue of~\cite[Theorem~1.1]{Fourfold}.

\begin{theorem}\label{thm:main}
Let $X$ be an IHS sixfold with $b_2(X)=23$. Then $X$ is deformation equivalent to the Hilbert scheme $S^{[3]}$ of three points on a K3 surface $S$.
\end{theorem}

The first step is to show that, after a suitable deformation, $X$ is projective and admits a Lagrangian fibration $f\colon X\to\PP^3$. The construction uses the hyperk\"ahler SYZ theorem of Engel and Mauri~\cite{EngelMauriSYZ} to obtain a Lagrangian fibration from a nef isotropic class. A key step in identifying the base with $\PP^3$ is to show that it has only quotient singularities. OpenAI~\cite[Proposition~7.6]{OAIProjectiveBases} proved this for $b_2(X)\ge5$. Zhiyu~Liu~\cite[Corollary~1.4]{LiuFinite} and Xu~\cite[Corollary~1.3]{Xu} independently proved it without this restriction. In general, if the base $B$ of a Lagrangian fibration from a $2n$-dimensional IHS manifold has only quotient singularities, then $B\simeq\PP^n$. See Liu~\cite[Theorem~1.2]{Liu} for a simplified proof of this implication and Kim~\cite{KimBases} for an exposition of the proof of~\cite[Proposition~11.1]{OAIProjectiveBases}.

To determine the polarization type of the smooth fibers, we use the weighted discriminant degree formula of Ehrhard~\cite{EhrhardDiscriminant}, which generalizes an earlier formula of Sawon~\cite{SawonDiscriminant}. We prove that the normalized Fujiki constant $c_X$ equals $1$ and that the hyperplane class $\ell$ has divisibility one. For a smooth fiber $F$ of $f$, the image of $H^2(X,\Z)\to H^2(F,\Z)$ is generated by a principal polarization. We further show that $X$ has the same Betti vector as an IHS sixfold of $K3^{[3]}$ type and that the image of the period map of $f$ is not contained in the hyperelliptic locus.

The reconstruction of the K3 surface via the relative canonical map is inspired by the work of Sawon~\cite{SawonJacobiansII} on Lagrangian fibrations by Jacobians. In our setting, however, a global family of curves is not given a priori. We descend the associated genus-three curve to the generic point $\eta$ of $\PP^3$ and show that its canonical plane model is the generic hyperplane section of a smooth quartic K3 surface $S\subset(\PP^3)^\vee$ of Picard number one. The generic fiber $X_\eta$ is a torsor under the Jacobian of this curve. We realize this torsor as the generic fiber of the support map on a moduli space of stable twisted sheaves on $S$. Thus $X$ is birational to this moduli space, which is of $K3^{[3]}$ type.

\medskip
\noindent\textbf{Structure of the paper.}
Section~\ref{sec:model} constructs the fibration and describes its singular fibers. Sections~\ref{sec:ramification} and~\ref{sec:integral} study the ramification and parabolic cohomology on a general line and determine the polarization of the smooth fibers and the Betti vector. Section~\ref{sec:hyperelliptic} excludes hyperelliptic Jacobians. Section~\ref{sec:quartic} constructs the quartic K3 surface and proves Theorem~\ref{thm:main}.

\medskip
\noindent\textbf{Use of AI tools.}
We developed the main arguments of this paper over multiple rounds of discussion with GPT-6 Astra and GPT-6.2 Astra. We independently checked and finalized the entire manuscript and take full responsibility for its contents.

\section{Characteristic Numbers and Lagrangian Models}\label{sec:model}

\subsection{The Fujiki constant and the Todd class}

Let $X$ be an IHS sixfold with $b_2(X)=23$. Write $q_0$ for the primitive integral Beauville--Bogomolov--Fujiki bilinear form on $H^2(X,\Z)$ and $q_0(u)=q_0(u,u)$. We normalize the Fujiki constant $c_X$ so that for every $u\in H^2(X,\Z)$,
\begin{equation}\label{eq:intro-fujiki}
  \int_X u^6=15c_X q_0(u)^3.
\end{equation}
Let $R=5760\int_X\sqrt{\td_X}$ and $\chi^p=\chi(X,\Omega_X^p)$. By~\cite[Lemma~2.7]{FWWZSixfold},
\begin{equation}\label{eq:R-integrality}
  R = 3948 + 19\chi^1 + \chi^2 \in \Z.
\end{equation}
The inequality of Beckmann and Song~\cite[Propositions~2.3--2.4]{BS}, in the form given in~\cite[(2.25)]{FWWZSixfold}, is
\begin{equation}\label{eq:R-upper}
  R \le 2880\,\frac{b_2(X)+4}{b_2(X)+1} = 3240,
\end{equation}
with equality if and only if $c_2(X)\in\SH^4(X,\Q)$, where $\SH^4(X,\Q)$ is the image of the cup product $\Sym^2 H^2(X,\Q)\to H^4(X,\Q)$.

\subsection{The Lagrangian fibration}

We first realize a prescribed primitive isotropic class, up to sign, as the pullback of a hyperplane class.

\begin{lemma}\label{lem:model}
Let $X$ be an IHS sixfold with $b_2(X)=23$ and let $\ell\in H^2(X,\Z)$ be primitive and isotropic. There is a projective deformation $X'$ of $X$ of Picard number two carrying a Lagrangian fibration $f\colon X'\to\PP^3$ whose hyperplane pullback is $\ell$ up to sign and parallel transport. The general fiber over each discriminant component is reduced of type $\mathrm I$, $\mathrm{II}$, $\mathrm{III}$, or $\mathrm{IV}$. We may choose $X'$ so that its rational transcendental Hodge structure has endomorphism algebra $\Q$.
\end{lemma}
\begin{proof}
\enlargethispage{.5\baselineskip}
Argue as in~\cite[Proposition~2.1]{FWZ} and~\cite[Lemma~2.2 and Proposition~4.2]{Fourfold}. The base is $\PP^3$ by~\cite[Corollary~1.3]{Xu} and~\cite[Theorem~1.2]{Liu} (cf.~\cite[Corollary~1.5]{LiuFinite}). Kim~\cite{KimBases} explains OpenAI's proof of~\cite[Proposition~11.1]{OAIProjectiveBases}.
\end{proof}

We denote the projective deformation of Lemma~\ref{lem:model} again by $X$ and write $f\colon X\to\PP^3$ for the fibration. Let $\ell=f^*c_1(\OO_{\PP^3}(1))$, $d=\divis_{q_0}(\ell)$, and let $F$ be a smooth fiber.

\begin{proposition}\label{prop:sixfold-fiber-polarization}
The restriction $H^2(X,\Z)\to H^2(F,\Z)$ has kernel $\ell^\perp$ and image $m\Z E$, where $E$ is a primitive polarization and $m\ge1$. If $D=\int_F E^3/3!$, then
\begin{equation}\label{eq:fiber-product}
  D = c_X (d/m)^3.
\end{equation}
\end{proposition}
\begin{proof}
Let $H\in H^2(X,\Q)$ be ample. Since $[F]=\ell^3$ and $q_0(\ell)=0$, comparing coefficients in~\eqref{eq:intro-fujiki} gives
\begin{equation*}
  \int_F \alpha H^2 = 6 c_X q_0(\ell,\alpha) q_0(\ell,H)^2, \qquad
  \int_F \alpha^2 H = 6 c_X q_0(\ell,\alpha)^2 q_0(\ell,H)
\end{equation*}
for every $\alpha\in H^2(X,\Q)$. Since $F$ is Lagrangian, the $(2,0)$ and $(0,2)$ parts of $\alpha$ restrict to zero. If $\alpha\in\ell^\perp$, both integrals vanish, so $\alpha|_F=0$ by the Hodge index theorem. Conversely, $q_0(\ell,H)>0$, so the first integral is nonzero if $\alpha\notin\ell^\perp$.

The integral kernel is also $\ell^\perp$ since $H^2(F,\Z)$ is torsion-free. The restriction of $H$ is ample, so the saturation of the image is generated by a primitive polarization $E$. For $x\in H^2(X,\Z)$ with $q_0(\ell,x)=d$, the class $x|_F$ generates the image and $\int_F xH^2>0$. Hence $x|_F=mE$, and~\eqref{eq:intro-fujiki} gives
\[
  6m^3D=\int_F x^3=6c_Xd^3.\qedhere
\]
\end{proof}

We also write $E$ for the alternating form on $\Lambda=H_1(F,\Z)$. Its elementary divisors are $(1,a,e)$ with $a\mid e$, so $D=ae$. Fix $x\in H^2(X,\Z)$ with $q_0(\ell,x)=d$.

\subsection{The singular fibers}

Fix a general line $L\subset\PP^3$ meeting the discriminant $\Delta$ transversely in its smooth locus. Write $L\cap\Delta=\{p_1,\ldots,p_N\}$ and $L^\circ=L\setminus\Delta$. The singular fibers at these points have the local models of Kim~\cite[Theorems~5.1.1 and~5.2.1]{KimKodaira}. Let $T_i$ be the local monodromy on $\Lambda$ around $p_i$ and write $r_i=\rk(T_i-I)$. The ramification along $L$ is $\kappa=\sum_i r_i$.

Choose an ample class $H'\in H^2(X,\Q)$ with $H'|_F=E$. For these reduced fibers, Ehrhard~\cite[Theorem~2.14]{EhrhardDiscriminant} gives
\begin{equation*}
  w_i = \frac{1}{D} \sum_Z \mu_Z \int_Z \frac{(H')^2}{2!}, \qquad W_D = \sum_{i=1}^N w_i,
\end{equation*}
where $w_i$ is the discriminant weight at $p_i$ and $W_D$ is the weighted degree on $L$. Here $Z$ runs over the abelian surfaces in the singular locus of the fiber over $p_i$ and $\mu_Z$ is the transverse Milnor number.

We can compute these weights from the polarization on the singular locus of each fiber.

\begin{lemma}\label{lem:local-fibers}
For a fiber over $p_i$, we have
\begin{enumerate}
\item For type $\mathrm{I}_{k_i}$, let $v\in\Lambda$ be the primitive vanishing cycle and $\delta_i=\divis_E(v)$. Then $r_i=1$, $w_i=k_i/\delta_i$, and $\delta_i\mid e$.
\item In types $\mathrm{II}$, $\mathrm{III}$, and $\mathrm{IV}$, the special fiber after good reduction has the form $(A\times B)/G$, where $A$ is an elliptic curve, $B$ is an abelian surface, and $G$ is a finite group of translations. Let $a_i$ be the degree on $A\times\{0\}$ of the polarization pulled back to $A\times B$. Then $r_i=2$, $a_i\mid e$, and $w_i=\mu_i/a_i$. Table~\ref{tab:kodaira-invariants} gives the transverse Milnor number $\mu_i$ and the local monodromy order $r_0$. The group $G$ is trivial in type~$\mathrm{II}$ and in all three types when $D=1$.
\end{enumerate}
\end{lemma}
\begin{proof}
For type $\mathrm I_{k_i}$, this follows from~\cite[Lemma~2.3]{Fourfold}.

For the additive types, the local model follows from~\cite[Propositions~6.2.1--6.2.2]{KimKodaira}. The polarization calculation in~\cite[proof of Lemma~2.4]{Fourfold} also applies to the abelian surface $B$. It gives $a_i\mid e$ and $\deg(B/G)=D/a_i$, hence $w_i=\mu_i/a_i$. When $D=1$, the same argument gives $G=0$.
\end{proof}

In Table~\ref{tab:kodaira-invariants}, the polarization degree is that on each abelian surface in the singular locus. The order of the semisimple part of $T_i$ is $r_0$, and the log canonical threshold of the transverse fiber is $\mathrm{lct}_i$.

\begin{table}[htbp]
\centering
\renewcommand{\arraystretch}{1.3}
\begin{tabular*}{\textwidth}{@{\extracolsep{\fill}}ccccccc@{}}
\toprule
Type & $r_i$ & $r_0$ & Euler weight & Polarization degree & $w_i$ & $1-\mathrm{lct}_i$ \\
\midrule
$\mathrm{I}_{k_i}$ & $1$ & $1$ & $k_i$ & $D/\delta_i$ & $k_i/\delta_i$ & $0$ \\
$\mathrm{II}$  & $2$ & $6$ & $\mu_i=2$ & $D/a_i$ & $2/a_i$ & $2/12$ \\
$\mathrm{III}$ & $2$ & $4$ & $\mu_i=3$ & $D/a_i$ & $3/a_i$ & $3/12$ \\
$\mathrm{IV}$  & $2$ & $3$ & $\mu_i=4$ & $D/a_i$ & $4/a_i$ & $4/12$ \\
\bottomrule
\end{tabular*}
\caption{Local invariants of the singular fibers}
\label{tab:kodaira-invariants}
\end{table}

By Ehrhard's degree formula~\cite[(12)]{EhrhardDiscriminant},
\begin{equation*}
  W_D = 24 \left( \frac{3! \int_X \sqrt{\td_X}}{D} \right)^{1/3}.
\end{equation*}
Together with~\eqref{eq:R-upper}, this gives
\begin{equation}\label{eq:todd-budget}
  D W_D^3 = \frac{72}{5} R \le 36^3.
\end{equation}

\section{Ramification Along a General Line}\label{sec:ramification}

We can bound $\kappa$ by passing to principally polarized abelian threefolds and using the associated genus-three curves.

\begin{proposition}\label{prop:sixfold-genus-three-ramification}
Let $X$ be a very general projective deformation with Lagrangian fibration $f\colon X\to\PP^3$ as in Lemma~\ref{lem:model}. For a general line $L$ transverse to the discriminant of $f$, we have $\kappa\le36$.
\end{proposition}

\subsection{Principally polarized quotients}

Over the smooth locus of $f$, let $\mathcal A$ be the abelian scheme with fibers $\mathcal A_b=\operatorname{Alb}(F_b)$ and with the primitive polarization $E$ of Proposition~\ref{prop:sixfold-fiber-polarization}. We first show that its principally polarized quotients are generically Jacobians.

\begin{lemma}\label{lem:irreducible}
In the setting of Lemma~\ref{lem:model}, the period map of $f$ is generically finite onto its image, and a general fiber of $\mathcal A$ is simple. Every principally polarized abelian threefold isogenous to the geometric generic fiber of $\mathcal A$ is the Jacobian of a smooth genus-three curve.
\end{lemma}
\begin{proof}
The same proof as in~\cite[Lemma~3.1]{Fourfold} shows the first assertion. Therefore, the geometric generic fiber is simple. Any principally polarized threefold isogenous to it is also simple, hence a Jacobian by~\cite[p.~323]{LachaudRitzenthalerZykin}.
\end{proof}

\begin{lemma}\label{lem:quotients}
On a finite \'etale cover of $L^\circ$, the pullback of $\mathcal A$ admits an isogeny to a principally polarized abelian scheme with the following properties.
\begin{enumerate}
\item Above an additive fiber with $G$ trivial, its special fiber after good reduction is $A'\times B'$ with the product principal polarization, where $A'$ is isogenous to $A$ and $B'$ to $B$.
\item Above each puncture of type $\mathrm I_k$, its period map intersects the toroidal boundary with total multiplicity at least $k$ times the degree of the cover.
\end{enumerate}
\end{lemma}
\begin{proof}
We construct the isogeny by enlarging the homology lattice one prime at a time. At each additive fiber with $G$ trivial, the construction preserves the decomposition into elliptic and abelian surface factors.

For each prime $p$ such that both $v_p(a)$ and $v_p(e)$ are odd, multiply $E$ by $p$ once. Denote the resulting form by $E'$. For each prime $p$, at most one elementary divisor of $E'$ has odd valuation. On $\Lambda_p=\Lambda\otimes\Z_p$ consider the overlattice
\begin{equation*}
  \Lambda'_p = \sum_{j \ge 0} p^{-j}\bigl\{x \in \Lambda_p : E'(x,\Lambda_p) \subset p^{2j}\Z_p\bigr\}.
\end{equation*}
Choose a basis of $\Lambda_p$ in which $E'$ is a direct sum of three alternating blocks. For each basis pair $u,v$ with $E'(u,v)=p^b$, the corresponding basis vectors of $\Lambda'_p$ are $u/p^{\lfloor b/2\rfloor}$ and $v/p^{\lfloor b/2\rfloor}$. Their pairing is $1$ if $b$ is even and $p$ if $b$ is odd. Thus the discriminant group at $p$ is trivial or is a symplectic plane $\F_p^2$. In the latter case, the self-dual overlattices of $\Lambda'_p$ are precisely the inverse images of the lines in $(\Lambda'_p)^\vee/\Lambda'_p\simeq\F_p^2$. 

For each prime $p$ for which a block with pairing $p$ occurs, take all lines in the discriminant group $\F_p^2$ of that block, the set of which is preserved under monodromy actions. Therefore, we can define a finite \'etale cover of $L^{\circ}$ by
\[
\bigl\{(b,(\ell_p)_p)\mid b\in L^\circ,\ \ell_p\text{ is a line in }(\Lambda'_{p,b})^\vee/\Lambda'_{p,b}\text{ for each such }p\bigr\}\longrightarrow L^\circ,\ \ (b,(\ell_p)_p)\longmapsto b.
\]
On this cover, the chosen lines determine a self-dual overlattice $\Lambda_H$ of $\Lambda$ for $E'$. The quotient by $\Lambda_H/\Lambda$ has homology lattice $\Lambda_H$, on which $E'$ defines a principal polarization.

For~\textup{(1)}, the factors from $A$ and $B$ are orthogonal for $E'$, and each chosen line lies in the discriminant group of one factor. Thus the quotient is the product of the corresponding principally polarized quotients of $A$ and $B$.

For~\textup{(2)}, fix the primitive vanishing cycle $v$ at a puncture of type $\mathrm{I}_k$. At a prime $p$, let $b_v=v_p(\divis_{E'}v)$ and let $s$ be the largest integer such that $p^{-s}v\in\Lambda'_p$. Fix a pair $u,w$ in the chosen basis with $E'(u,w)=p^b$. Write $x$ and $y$ for the coefficients of $u$ and $w$ in $v$, and put $j_b=\min\{v_p(x),v_p(y)\}$ for this pair. Then $b+j_b\ge b_v$. It follows that
\begin{equation*}
  2\bigl(j_b + \lfloor b/2\rfloor\bigr) \ge b_v - 1,
\end{equation*}
and hence $2s\ge b_v-1$. For each self-dual overlattice $\Lambda_H$, let $s_H$ be the positive integer for which $v/s_H$ is primitive in $\Lambda_H$.

If $2s=b_v-1$, a block with $j_b+\lfloor b/2\rfloor=s$ must have $j_b=0$ and $b=b_v$ odd. By the choice of $E'$, the pairing of the two basis vectors in every other block has even $p$-adic valuation. Thus $p^{-s-1}v$ belongs to the dual of $\Lambda'_p$ and represents a nonzero vector in its discriminant group $\F_p^2$. The line spanned by the class of $p^{-s-1}v$ gives $v_p(s_H)=s+1$, and each of the other $p$ lines gives $v_p(s_H)=s$. Of the $p+1$ lines in $\F_p^2$, one gives $p^{2v_p(s_H)-b_v}=p$ and the others give $p^{2v_p(s_H)-b_v}=p^{-1}$. The average over all lines is therefore $1$.

If $2s\ge b_v$, each term $p^{2v_p(s_H)-b_v}$ in the average is at least one.

As in the proof of~\cite[Lemma~3.5]{Fourfold}, the normalized boundary intersection multiplicity is the average of the monodromy coefficients, which is at least $k$ by the preceding calculation.
\end{proof}

\subsection{The Hodge bundle and canonical conics}

We compute the Hodge degree on a cover with unipotent monodromy.

\begin{lemma}\label{lem:hodge-extension}
On the general line $L$, let $\mathcal E_0$ be the Hodge extension obtained from the Deligne extension with residues in $(-1,0]$. For a finite cover $g\colon L'\to L$ with unipotent local monodromies, let $\mathcal E'$ be the Hodge extension on $L'$. Then
\[
  \mathcal E_0\simeq T_{\PP^3}|_L,
  \qquad \frac{\deg\det\mathcal E'}{\deg g}=4-\sum_{r_i=2}\frac{\mu_i}{12}.
\]
For the local cover $t=s^{r_0}$ at $p_i$ with $r_i=2$, the inclusion is given in suitable bases by
\[
  \mathcal E'\xrightarrow{\operatorname{diag}(s,1,1)}g^*\mathcal E_0,
\]
with the first coordinate belonging to the moving elliptic curve.
\end{lemma}
\begin{proof}
The regular Hodge extension in~\cite[\S2, (7)]{BakkerSchnellHwang} gives $\mathcal E_0\simeq T_{\PP^3}|_L$, so $\deg\det\mathcal E_0=4$. Unipotent points require no modification under finite base change.

The degree formula and the local description of $\mathcal E'\hookrightarrow g^*\mathcal E_0$ under ramified base change both follow from~\cite[Lemma~4.1 and its proof]{FWZ} with $n=3$.
\end{proof}

Let $A$ be a discrete valuation ring over $\C$ with fraction field $K$, and let $f\colon\mathcal C\to\Spec A$ be a family of stable hyperelliptic curves of genus three with smooth generic fiber $\mathcal C_K$. Write $E_{\mathrm{st}}=f_*\omega_{\mathcal C/A}$ for the rank-three Hodge bundle and $E_{\mathrm{st},K}=H^0(\mathcal C_K,\omega_{\mathcal C_K})$ for its generic fiber. The canonical map $\mathcal C_K\to\PP(E_{\mathrm{st},K}^{\vee})$ has degree two onto a smooth conic. Choose a primitive section $Q$ of $\Sym^2 E_{\mathrm{st}}$ whose restriction to $K$ defines this conic.

\begin{lemma}\label{lem:sixfold-stable-conic}
We have
\[
  \ord(\det Q)\le \ord\xi_1+\ord\delta_1,
\]
where the orders on the right side are given by the pullbacks of the boundary divisors $\xi_1$ and $\delta_1$ to $\Spec A$.
\end{lemma}
\begin{proof}
The stack of stable hyperelliptic curves of genus three is smooth, with boundary divisors $\xi_{\mathrm{irr}}$, $\xi_1$, and $\delta_1$~\cite{CornalbaHyperellipticPic}. The canonical image of a smooth hyperelliptic curve $C$ of genus three is a plane conic. Its defining quadratic form spans a line in $\Sym^2 H^0(C,\omega_C)$~\cite[\S13]{GeerKouvidakisHodge}.

At the generic point of each boundary divisor, let $R$ be the local ring and write $L_{\operatorname{Frac}(R)}$ for the line generated by the quadratic form over its fraction field. Its extension over $R$ is $L_{\operatorname{Frac}(R)}\cap\Sym^2 E_R$. This gives a line bundle on an open substack whose complement has codimension at least two. Since $\overline{\mathcal H}_3$ is smooth, this line bundle extends uniquely to a line bundle $\mathcal K$ on $\overline{\mathcal H}_3$.

On the open substack, the inclusion is a section of $\mathcal{H}om(\mathcal K,\Sym^2 E)\simeq\Sym^2 E\otimes\mathcal K^{-1}$. In local frames its coefficients are regular at every codimension-one point, so normality gives a unique global extension. The determinant of the resulting quadratic form is a section of $(\det E)^2\otimes\mathcal K^{-3}$.

At a general point of $\xi_{\mathrm{irr}}$, the canonical conic remains smooth, so $\ord_{\xi_{\mathrm{irr}}}(\det Q)=0$. Take a disk with parameter $s$ meeting $\xi_1$ or $\delta_1$ transversely at a general point at $s=0$. Over the punctured disk, the models are
\[
  y^2=\prod_{j=1}^4\bigl(x-su_j(s)\bigr)\,g_4(x,s)
  \qquad\text{and}\qquad
  y^2=\prod_{j=1}^3\bigl(x-s^2u_j(s)\bigr)\,g_5(x,s),
\]
respectively, where in each case the $u_j(0)$ are distinct and $g_d(x,0)$ has degree $d$ with distinct nonzero roots. In both cases, the Hodge basis $X=s\,dx/y$, $Y=x\,dx/y$, $Z=x^2\,dx/y$ gives the canonical conic $XZ=sY^2$, whose determinant vanishes to order one at $s=0$. Thus $\operatorname{div}(\det Q)=\xi_1+\delta_1$ on $\overline{\mathcal H}_3$.

Let $\widetilde Q$ be the pullback of a local generator of $\mathcal K$. Since $Q$ is primitive and defines the same generic conic, $\widetilde Q=s^mQ$ up to a unit for some $m\ge0$. Hence $\ord_s(\det Q)=\ord_s\xi_1+\ord_s\delta_1-3m\leq\ord_s\xi_1+\ord_s\delta_1$.
\end{proof}

\begin{lemma}\label{lem:sixfold-hyperelliptic-ramification}
Let $\pi\colon L'\to L$ be a finite cover whose restriction over $L^\circ$ is a connected component of the cover in Lemma~\ref{lem:quotients}. Let $\mathcal A'$ be the principally polarized abelian scheme constructed on that component. Suppose that its geometric generic fiber is the Jacobian of a smooth hyperelliptic curve. Then
\[
  \sum_{q\ {\rm over\ type}\ \mathrm I} k'_q
  +2\sum_{q\ {\rm over\ additive\ fibers}} e_q \le 36\deg\pi,
\]
where $k'_q$ is the intersection multiplicity at $q$ of the extended period map of $\mathcal A'$ with the toroidal boundary, and $e_q$ is the ramification index of $\pi$ at $q$.
\end{lemma}
\begin{proof}
By~\cite[Theorem~1.3.1(i)]{LachaudRitzenthalerZykin}, the hyperelliptic curve descends to $\C(L')$ with Jacobian isomorphic to the generic fiber of $\mathcal A'$ as a principally polarized abelian variety. After a further finite cover of $L'$, the generic curve extends to a family of stable curves over the entire base. If the further cover has degree $d$, both sides of the desired inequality are multiplied by $d$, so it suffices to prove it after this base change.

Write $E_0=\pi^*\mathcal E_0$. Let $K\subset\Sym^2 E_0$ be the saturation of the line spanned by the quadratic form $Q$ of Lemma~\ref{lem:sixfold-stable-conic} at the generic point of $L'$. For $q\in L'$, let $m_0(q)=\ord_q(\det Q_0)$, where $Q_0$ is a local generator of $K\subset\Sym^2 E_0$ at $q$. These local determinants glue to a section of $(\det E_0)^2\otimes K^{-3}$.

Let $\mathcal C\to L'$ be the family of stable hyperelliptic curves obtained after base change, and let $s$ be a local parameter at $q\in L'$. By the hyperelliptic boundary relation~\cite{CornalbaHarris,CornalbaHyperellipticPic},
\[
  28\deg\det E_{\mathrm{st}}=\sum_q(3\ord_q\xi_{\mathrm{irr}}+8\ord_q\xi_1+8\ord_q\delta_1).
\]
By Lemma~\ref{lem:hodge-extension}, we have
\[
  \deg\det E_{\mathrm{st}}=4\deg\pi-\sum_{\pi(q)\in\{p_i:r_i=2\}}\frac{e_q}{r_0}.
\]
If $\pi(q)=p_i$ with $r_i=2$, the Jacobian has good reduction, so $\ord_q\xi_{\mathrm{irr}}=\ord_q\xi_1=0$. We can write the boundary relation as
\begin{equation}\label{eq:ch-master}
\begin{aligned}
  \frac{112}{3}\deg\pi
  ={}&\sum_q(\ord_q\xi_{\mathrm{irr}}+2\ord_q\xi_1)+\frac{2}{3}\sum_q m_0(q)\\
  &+\frac{2}{3}\sum_{\pi(q)\notin\{p_i:r_i=2\}}
    \bigl(\ord_q\xi_1+4\ord_q\delta_1-m_0(q)\bigr)\\
  &+\sum_{\pi(q)\in\{p_i:r_i=2\}}
    \left(12\frac{e_q}{r_0}+\frac{2}{3}\left(4\ord_q\delta_1-4\frac{e_q}{r_0}-m_0(q)\right)\right).
\end{aligned}
\end{equation}
We estimate the right-hand side term by term. 

\begin{enumerate}
\item[\textup{(i)}] By the Picard--Lefschetz formula, $k'_q=\ord_q\xi_{\mathrm{irr}}+2\ord_q\xi_1$ whenever $\pi(q)$ has type~$\mathrm I$.

\item[\textup{(ii)}] By Lemma~\ref{lem:hodge-extension} and $T_{\PP^3}|_L\simeq\OO_L(2)\oplus\OO_L(1)^{\oplus2}$, we have $E_0\simeq\pi^*\OO_L(2)\oplus\pi^*\OO_L(1)^{\oplus2}$. The projection of $K$ to $\Sym^2(\pi^*\OO_L(1)^{\oplus2})$ is nonzero since the generic quadratic form is nondegenerate. Thus $\deg K\le2\deg\pi$. It follows that
\[
  \sum_q m_0(q)=8\deg\pi-3\deg K\ge 2\deg\pi.
\]

\item[\textup{(iii)}] If $\pi(q)\notin\{p_i:r_i=2\}$, then $E_{\mathrm{st}}=E_0$ locally at $q$, so Lemma~\ref{lem:sixfold-stable-conic} gives $m_0(q)\le\ord_q\xi_1+\ord_q\delta_1$. The third term is therefore nonnegative.

\item[\textup{(iv)}] If $\pi(q)=p_i$ with $r_i=2$, we obtain a local basis of $E_0$ by multiplying one basis vector in a suitable local basis of $E_{\mathrm{st}}$ by $s^{-e_q/r_0}$. In this local basis of $E_0$ the determinant is $s^{2e_q/r_0}\det Q$, so $m_0(q)\le\ord_q\delta_1+2e_q/r_0$.

When $\pi(q)=p_i$ with $r_i=2$ and $G$ trivial, we work over the cover $t=s^{r_0}$. Since the Jacobian has good reduction on this cover, the curve has stable reduction~\cite[Theorem~2.4]{DeligneMumfordIrreducibility}. By Lemma~\ref{lem:quotients}\textup{(1)}, the Jacobian of the special fiber is the polarized product $A'\times B'$, so $\ord_q\delta_1\ge1$.

For $\ord_q\delta_1\ge2$ we have $m_0\le\ord_q\delta_1+2\le4(\ord_q\delta_1-1)$. If $\ord_q\delta_1=1$, the proof of Lemma~\ref{lem:sixfold-stable-conic} gives a basis $X,Y,Z$ of $E_{\mathrm{st}}$ in which the canonical conic is $XZ=sY^2$ and $X$ restricts at $s=0$ to a nonzero differential on the elliptic factor $A'$ of Lemma~\ref{lem:quotients}\textup{(1)}. Hence Lemma~\ref{lem:hodge-extension} gives the basis $X/s,Y,Z$ of $E_0$. In this basis the primitive quadratic form is $(X/s)Z-Y^2$, whose determinant is a unit. Thus $m_0(q)=0$. Combining the two cases and pulling back to $L'$ gives $m_0(q)\le4(\ord_q\delta_1-e_q/r_0)$ at every $q$ over a point $p_i$ with $r_i=2$ and $G$ trivial.

For $q$ over a point $p_i$ with $r_i=2$, we have $\ord_q\xi_1=0$, and the estimates give
\[
  12\frac{e_q}{r_0}+\frac{2}{3}\left(4\ord_q\delta_1-4\frac{e_q}{r_0}-m_0(q)\right)\ge
  \begin{cases}
    12e_q/r_0=\mu_i e_q\ge2e_q & \text{if $G$ is trivial},\\
    8e_q/r_0\ge2e_q & \text{if $G$ is nontrivial}.
  \end{cases}
\]
If $G$ is nontrivial, the fiber has type~$\mathrm{III}$ or~$\mathrm{IV}$, so $r_0\le4$.
\end{enumerate}

Summing over the points above type~$\mathrm I$ in~\textup{(i)} and using $\sum_q m_0(q)\ge2\deg\pi$ in~\eqref{eq:ch-master} gives the assertion.
\end{proof}

\begin{proof}[Proof of Proposition~\ref{prop:sixfold-genus-three-ramification}]
Consider the finite cover in Lemma~\ref{lem:quotients}. By Lemma~\ref{lem:irreducible}, the generic principally polarized quotient on each component is a Jacobian of a genus $3$ curve.

If the generic curve is hyperelliptic, Lemma~\ref{lem:sixfold-hyperelliptic-ramification} gives the required estimate on that component.

Now we consider the case that the generic curve is nonhyperelliptic. The Siegel modular form $\chi_{18}$ has weight $18$ and is, up to a nonzero scalar, the product of the $36$ even theta constants in genus three. In the nonhyperelliptic case, $\chi_{18}$ is generically nonzero~\cite[Section~3]{CleryFaberVanDerGeerGenusThree}. On a further cover $L'$ with unipotent local monodromy, the pullback of $\chi_{18}$ is a section of $\lambda^{18}$, where $\lambda=\det\mathcal E'$ is the Hodge line bundle. By Lemma~\ref{lem:hodge-extension},
\[
  \deg(\lambda^9)=\deg(L'\to L)\left(36-\sum_{r_i=2}\frac{9\mu_i}{12}\right).
\]
By~\cite[Section~3, (3)]{CleryFaberVanDerGeerGenusThree}, $\chi_{18}$ vanishes to order two along the toroidal boundary of $\mathcal A_3$.

At a point $p_i$ with $r_i=2$ and $G$ trivial, the pullback of $\chi_{18}$ to the cover $t=s^{r_0}$ vanishes to order at least six at $s=0$ by Lemma~\ref{lem:quotients}\textup{(1)} and~\cite[Lemma~7.7]{CleryFaberVanDerGeerGenusThree}. Thus $\tfrac12\ord_q(\chi_{18})\ge3e_q/r_0$ at each $q\in L'$ over $p_i$. Since the ramification indices over $p_i$ sum to $\deg(L'\to L)$, we obtain
\[
\begin{aligned}
  \frac12\sum_{q\mapsto p_i}\ord_q(\chi_{18})+\frac{9\mu_i}{12}\deg(L'\to L)
  &\ge \left(\frac{3}{r_0}+\frac{9\mu_i}{12}\right)\deg(L'\to L)\\
  &=\mu_i\deg(L'\to L)\ge2\deg(L'\to L).
\end{aligned}
\]
If $G$ is nontrivial, then $\mu_i\in\{3,4\}$, so $\frac{9\mu_i}{12}\deg(L'\to L)\ge\frac94\deg(L'\to L)>2\deg(L'\to L)$.

Since $\tfrac12\sum_q\ord_q(\chi_{18})=\deg(\lambda^9)$, the preceding estimates give the same bound as in the hyperelliptic case. Summing over the components and dividing by the degree of the cover, we obtain from Lemma~\ref{lem:quotients}\textup{(2)} that
\[
  \kappa=\sum_i r_i\le\sum_{r_i=1}k_i+2\#\{i:r_i=2\}\le36.
\]
\end{proof}
\section{Parabolic Cohomology and the Fiber Polarization}\label{sec:integral}

\subsection{Bounds on the rank of parabolic cohomology}

Choose an open set $B'\subset\PP^3$ with complement of codimension at least two such that $\Delta\cap B'$ is smooth and the local models of Lemma~\ref{lem:local-fibers} apply there. Write $j_B\colon U=B'\setminus\Delta\hookrightarrow B'$, $j\colon L^\circ\hookrightarrow L$, and $V=R^1f_{U*}\Z$. As in~\cite[\S4.2]{Fourfold}, the form $(u,v)\mapsto v(eE^{-1}u)$ on the fiber $\Lambda^\vee$ of $V$ induces a symmetric pairing on $P=H^1(L,j_*(V|_{L^\circ}))$ by cup product.

\begin{lemma}\label{lem:rank}
Let $L_i$ be the saturation of $(T_i-I)\Lambda$ in $\Lambda$. For each prime $p$, the submodules $L_i\otimes\Z_p$ span $\Lambda\otimes\Z_p$. The group $P$ is free of rank $\kappa-12$.
\end{lemma}

\begin{proof}
As in the proof of~\cite[Lemma~4.1]{Fourfold}, with an abelian surface in place of the elliptic curve in the local models, $H_1(F,\Z)$ is free for every fiber $F$ over $B'$. Thus $H^2(F,\Z)$ is torsion-free. Since $\ell$ is primitive, the same proof shows that the $L_i\otimes\Z_p$ span $\Lambda\otimes\Z_p$ for every prime $p$ and that $P$ is torsion-free. Finally, $\rk P=\kappa-2\rk V=\kappa-12$ by~\cite[proof of Proposition~3.2]{FWZ}.
\end{proof}

We then compare the pairing on $P$ with the form $q_\ell$ induced by $q_0$ on $Q_\ell=\ell^\perp/\Z\ell$.

\begin{proposition}\label{lem:parabolic-block}
The Leray filtration and restriction to $L$ induce a primitive embedding $Q_\ell\hookrightarrow P$. The induced pairing on $Q_\ell$ is $\pm t q_\ell$, where $t=em/d$.
\end{proposition}
\begin{proof}
The primitive embedding follows by the argument of~\cite[Proposition~4.2]{Fourfold}, with the irreducible curve components of $\PP^3\setminus B'$ in place of the points of $\PP^2\setminus B'$ in the fourfold case. As in~\cite[proof of Proposition~4.3]{Fourfold}, fiber integration for $(e/D)E^2/2!$ gives the coefficient $\pm(e/D)c_X(d/m)^2=\pm t$ by~\eqref{eq:fiber-product}.
\end{proof}

\subsection{Determinant bounds and the Betti vector}\label{sec:det}

The upper bound for $|\det P|$ comes from the monodromy at the points of $L\cap\Delta$.

\nopagebreak
\begin{lemma}\label{lem:determinant}
As in~\cite[\S5, before Proposition~5.1]{Fourfold}, let $y_1,\ldots,y_\kappa$ be the list obtained by taking $ek_i/\delta_i$ when $r_i=1$ and $e/a_i,\,(\mu_i-1)e/a_i$ when $r_i=2$. Then $\sum_jy_j=eW_D$ and
\begin{equation}\label{eq:parabolic-det-upper}
  \lvert\det P\rvert \le e^{-8} a^4 \prod_{j=1}^\kappa y_j
  \le e^{2\kappa/3 - 8} a^{4 - \kappa/3} \left(\frac{36}{\kappa}\right)^\kappa.
\end{equation}
\end{lemma}
\begin{proof}
The first inequality follows as in~\cite[proofs of Lemmas~5.2--5.3]{Fourfold}, using the map $eE^{-1}\colon\Lambda^\vee\to\Lambda$, whose cokernel has order $e^4/a^2$. The second inequality follows as in~\cite[Proposition~5.1]{Fourfold}, combining $W_D\le36/(ae)^{1/3}$ from~\eqref{eq:todd-budget} in the last step.
\end{proof}

We use the Smith invariant factors of $q_0$ to choose the isotropic class $\ell$ and give the lower bound of $|\operatorname{det}(P)|$. The following lattice-theoretic lemma is from~\cite[Lemma~5.4]{Fourfold}. 

\begin{lemma}\label{lem:smith-choice}
Let $n_1\mid\cdots\mid n_{23}$ be the positive Smith invariant factors of $q_0$. Set $A=n_5$. Then
\begin{enumerate}
\item There exists a primitive isotropic class $\ell\in H^2(X,\Z)$ with $d\coloneqq \divis_{q_0}(\ell)\mid A$.
\item For every primitive isotropic $\ell$ and every prime $p$, at least $17$ Smith invariant factors of $q_\ell$ are divisible by $p^{v_p(A)}$.
\end{enumerate}
\end{lemma}

\begin{proposition}\label{thm:smith}
Let $X$ be an IHS sixfold with $b_2(X)=23$. Then
\begin{enumerate}
\item Its normalized Fujiki constant $c_X=1$, and the first five Smith invariant factors of $q_0$ are one.
\item If $\ell$ is chosen as in Lemma~\ref{lem:smith-choice}\textup{(1)}, its divisibility is one. For a smooth fiber $F$ of the fibration on the deformation $X'$ of Lemma~\ref{lem:model}, the image of $H^2(X',\Z)\to H^2(F,\Z)$ is generated by a principal polarization.
\end{enumerate}
\end{proposition}
\begin{proof}
By~\eqref{eq:fiber-product}, $D=ae$, and $t=em/d$, we have $t^3=e^3c_X/D=e^2c_X/a$.

As in the proof of~\cite[Lemma~2.1]{Fourfold}, the polarized Fujiki relation gives $v_p(c_X)\ge-1$ for every prime $p$.

Since $a \mid e$ and $v_p(c_X) \ge -1$, the identity $t^3 = e^2 c_X / a$ implies that $t \in \Z_{\ge 1}$ and $2v_p(e) - v_p(a) \le 3v_p(t) + 1$ for every prime $p$. Hence
\begin{equation*}
  2\bigl(v_p(e) - v_p(a)\bigr) \le 2v_p(e) - v_p(a) \le 3v_p(t) + 1.
\end{equation*}
If $v_p(t)=0$, then $v_p(e)=v_p(a)$. If $v_p(t)\ge1$, the same inequality gives $v_p(e)-v_p(a)\le2v_p(t)$. Thus $e\mid at^2$. Also $e=td/m\le tA$, since $d\mid A$.

By Proposition~\ref{prop:sixfold-genus-three-ramification}, Lemma~\ref{lem:rank} and Proposition~\ref{lem:parabolic-block}, we have $21=\rk Q_\ell\le\rk P=\kappa-12\le24$. Thus $33\le\kappa\le36$.

Since $Q_\ell$ has corank $\kappa-33$ in $P$, the argument in the proof of~\cite[Theorem~1.1]{Fourfold} gives $t^{54-\kappa}A^{50-\kappa}\mid\det P$ by Lemma~\ref{lem:smith-choice}\textup{(2)}. Combining this with~\eqref{eq:parabolic-det-upper}, we obtain
\begin{equation}\label{eq:master-smith-ineq}
  t^{54 - \kappa} A^{50 - \kappa} \le \lvert\det P\rvert
  \le e^{2\kappa/3 - 8} a^{4 - \kappa/3} \left(\frac{36}{\kappa}\right)^\kappa.
\end{equation}

For $\kappa\in\{33,34\}$, the bound $e\le tA$ in~\eqref{eq:master-smith-ineq} gives
\begin{equation*}
  t^{62 - 5\kappa/3} A^{58 - 5\kappa/3} a^{\kappa/3 - 4} \le \left(\frac{36}{\kappa}\right)^\kappa.
\end{equation*}
Since $(36/\kappa)^\kappa<\min\{2^{62-5\kappa/3},2^{\kappa/3-4}\}$, we have $t=a=1$. As $e\mid at^2$, also $e=1$.

For $\kappa\in\{35,36\}$, by $e\leq tA$ in~\eqref{eq:master-smith-ineq} again,
\begin{equation*}
  t^4 a^{\kappa/3 - 4} \le \left(\frac{36}{\kappa}\right)^\kappa e^{5\kappa/3 - 58}.
\end{equation*}
When $\kappa=35$, the inequality $e\le at^2$ gives $t^{10/3} a^{22/3} \le (36/35)^{35} < 2^{10/3}$, so $t=a=e=1$.

If $\kappa=36$, then $t^4 a^8 \le e^2 \le a^2 t^4$, which forces $a = 1$, $e = t^2$, and equality throughout~\eqref{eq:parabolic-det-upper}. Equality in~\eqref{eq:parabolic-det-upper} gives $y_1=\cdots=y_{36}=e^{2/3}$. Since the $y_j$ are integers, $e$ is a cube of a positive integer. Now $e=t^2$ and $2v_p(e)\le3v_p(t)+1$ give $v_p(t)\le1$. Hence $v_p(e)\in\{0,2\}$, and divisibility by three forces $v_p(e)=0$ for every prime $p$.

Thus $D = a = e = t = c_X = 1$ in every case. Inequality~\eqref{eq:master-smith-ineq} now gives
\begin{equation*}
  A^{50 - \kappa} \le \left(\frac{36}{\kappa}\right)^\kappa < 2^{14},
\end{equation*}
while $50 - \kappa \ge 14$. Hence $A = 1$, which implies $d = 1$ and $m = td/e = 1$.
\end{proof}

Then we compute $W_1$ for the fibration of Proposition~\ref{thm:smith}. We first determine $w_i$ for every fiber of type~$\mathrm I$.

\begin{lemma}\label{lem:type-i-rulings}
For the fibration of Proposition~\ref{thm:smith}, $W_1=36$ and $k_i=1$ at every point of type $\mathrm I_{k_i}$.
\end{lemma}
\begin{proof}
Consider a fiber of type $\mathrm I_{k_i}$ over $p_i$. Let $\Gamma$ be the irreducible component of $\Delta$ containing $p_i$. Fix an irreducible component of $f^{-1}(\Gamma)_{\mathrm{red}}$. Since this divisor is disjoint from every smooth fiber, its class lies in $\ell^\perp$ by Proposition~\ref{prop:sixfold-fiber-polarization}. Since $\rho(X)=2$, we have $\NS(X)_\Q\cap\ell^\perp=\Q\ell$. Recall from~\cite[Theorem~5.1.1]{KimKodaira} that each component of $f^{-1}(p_i)$ normalizes to a $\PP^1$-bundle over an abelian surface. Since $\ell|_{f^{-1}(p_i)}=0$, the divisor has degree zero on every fiber of these $\PP^1$-bundles.

We claim that the divisor contains the entire fiber $f^{-1}(p_i)$. Suppose instead that it contains only some of the $k_i$ components. By Kim's description~\cite[Theorem~5.1.1]{KimKodaira}, a component outside the divisor meets one contained in it along a gluing section. A general $\PP^1$-fiber of the outside component therefore has positive intersection with the divisor, a contradiction to the degree-zero calculation above. Since the components in each monodromy orbit define a prime divisor over $\Gamma$, monodromy acts transitively on the components of $f^{-1}(p_i)$. Since $x$ is preserved by the monodromy action, it has the same degree on the $\PP^1$-fibers of all components of $f^{-1}(p_i)$.

Write $d_i$ for the common degree of $x$ on the $\PP^1$-fibers. Since $x-mH'\in\ell^\perp_\Q$ restricts to zero on each normalized component, the projective bundle formula and the definition of $w_i$ give
\[
6m^3D=\int_F x^3=3d_i m^2\sum_Z\int_Z(H')^2=6d_i m^2D\,w_i.
\]
Thus $m=d_iw_i=d_i k_i/\delta_i$, so $k_i\mid m\delta_i$.

By Proposition~\ref{thm:smith}, $D=m=1$, so $\delta_i=1$ and $k_i=1$ at every point of type $\mathrm I$. For $r_i=2$, the fibers split and $w_i=\mu_i$ by Lemma~\ref{lem:local-fibers}. In particular $W_1\in\Z$. By~\eqref{eq:R-integrality} and~\eqref{eq:todd-budget},
\[
  33\le\kappa\le W_1\le36,\qquad R=\frac{5W_1^3}{72}\in\Z.
\]
Hence $6\mid W_1$ and
\begin{equation}\label{eq:W1-saturation}
  W_1=36,\qquad R=3240. \qedhere
\end{equation}
\end{proof}

Thus $\int_X\sqrt{\td_X}=9/16$, and equality in~\eqref{eq:R-upper} gives $c_2(X)\in\SH^4(X,\Q)$. These assertions are invariant under deformation, so they hold for the original sixfold. By~\cite[Theorem~1.3]{FWWZSixfold}, its Betti vector is that of $S^{[3]}$, with $b_4=299$ and $b_6=2554$.

\section{Exclusion of Hyperelliptic Jacobians}\label{sec:hyperelliptic}

In this section, we use the equality $W_1=36$ in Lemma~\ref{lem:type-i-rulings} to show that the geometric generic fiber of $\mathcal A$ is not the Jacobian of a hyperelliptic curve.

\begin{lemma}\label{lem:sixfold-canonical-conics}
Let $f\colon X\to\PP^3$ be the fibration of Proposition~\ref{thm:smith}. Suppose that $\mathcal A_\eta\simeq\operatorname{Jac}(C_\eta)$ as principally polarized abelian varieties for a smooth hyperelliptic curve $C_\eta$ over the generic point $\eta$ of $\PP^{3}$. Then
\begin{enumerate}
\item The canonical conic of $C_\eta$ defined before Lemma~\ref{lem:sixfold-stable-conic} extends to the family of plane sections of a quadric $Q\subset(\PP^3)^\vee$ of rank at least three. The determinant divisor is reduced of degree two and is supported on components of $\Delta$ of type $\mathrm{III}$.
\item At a point $p_i$ with $r_i=2$, consider the stable reduction of the curve corresponding to the good reduction of its Jacobian after the base change $t=s^{r_0}$. The stable curve is a chain of smooth curves, with the genus of each component given by
\[
  (2,1)\quad\text{if the conic is smooth},\qquad
  (1,1,1)\quad\text{if the conic is singular}.
\]
At each node, the stable curve has local equation $xy=s$. In the first case, the automorphism induced by $s\mapsto\zeta_{r_0}s$ acts nontrivially only on the holomorphic differentials of the elliptic component. In the second case, $r_0=4$, and it acts nontrivially only on the holomorphic differentials of the middle elliptic component.
\end{enumerate}
\end{lemma}
\begin{proof}
Let $L\subset\PP^3$ be a general line transverse to $\Delta$. Since $D=m=1$, the group $G$ is trivial at every point $p_i$ with $r_i=2$ by Lemma~\ref{lem:local-fibers}. Apply~\eqref{eq:ch-master} on a cover $\pi\colon L'\to L$ giving stable reduction. At each $q\in L'$ over $p_i$, the local contribution is at least $12e_q/r_0=e_qw_i$ if $r_i=2$ and $e_qk_i=e_qw_i$ if $r_i=1$. These lower bounds sum to $W_1\deg\pi=36\deg\pi$, so equality holds in each of these bounds and $\sum_q m_0(q)=2\deg\pi$. For the line bundle $K\subset\Sym^2\mathcal E_0$ defined as in the proof of Lemma~\ref{lem:sixfold-hyperelliptic-ramification}, we obtain
\[
  \deg K=2,\qquad \deg\bigl((\det\mathcal E_0)^2\otimes K^{-3}\bigr)=2.
\]
If $q$ does not lie over a point $p_i$ with $r_i=2$, equality gives $\ord_q\delta_1=0$. At a point $p_i$ of type $\mathrm I$, the curve has stable reduction~\cite[Theorem~2.4]{DeligneMumfordIrreducibility}. Since $k_i=1$, there is one nonseparating node of thickness one. Thus $\ord_q\xi_1=0$ for every $q$ over $p_i$, and $m_0(q)\le\ord_q\xi_1+\ord_q\delta_1=0$.

At a point $p_i$ with $r_i=2$, the Jacobian has good reduction over $t=s^{r_0}$, and the curve admits stable reduction there~\cite[Theorem~2.4]{DeligneMumfordIrreducibility}. At $q=(s=0)$, the proof of Lemma~\ref{lem:sixfold-hyperelliptic-ramification} gives
\[
  m_0(q)=4(\ord_q\delta_1-1)\le\ord_q\delta_1+2,\qquad r_0\mid m_0(q),
\]
where the divisibility follows since the determinant is pulled back from $L$. Thus $(\ord_q\delta_1,m_0(q))=(1,0)$ or $(2,4)$. In the latter case $r_0=4$, and the determinant has a simple zero on $L$.

Since $\deg K=2$ on a general line, the argument in the proof of Lemma~\ref{lem:sixfold-stable-conic} gives $\OO_{\PP^3}(2)\hookrightarrow\Sym^2 T_{\PP^3}$. The Euler sequence gives
\[
  H^0(\PP^3,\Sym^2 T_{\PP^3}(-2))\simeq H^0((\PP^3)^\vee,\OO(2)).
\]
Thus the conics are plane sections of a fixed quadric $Q\subset(\PP^3)^\vee$. Since the generic conic is smooth, $\rk Q\ge3$. The determinant divisor is reduced of degree two and supported on components of $\Delta$ of type~$\mathrm{III}$.

At a point $p_i$ with $r_i=2$, the stable fiber is of compact type and has at most two nodes. It is therefore a chain of smooth curves of positive genus. By Lemma~\ref{lem:hodge-extension}, the automorphism induced by $s\mapsto\zeta_{r_0}s$ acts on holomorphic differentials with eigenvalues $1,1,\zeta_{r_0}$. If this automorphism interchanges the two end components, it also interchanges their spaces of holomorphic differentials, giving a pair of opposite eigenvalues. This is impossible since $r_0\ge3$. Thus it preserves each component and fixes every node.

The automorphism acts nontrivially on the holomorphic differentials of exactly one component. We claim that this component is an elliptic curve. Otherwise, this component has genus two, and its quotient by the cyclic group generated by the automorphism has genus one. Riemann--Hurwitz gives total ramification two, whereas a ramified cyclic cover has at least two branch points, each contributing at least $r_0/2$, a contradiction.

At a node with local equation $xy=s^n$, comparing the action of this automorphism on the tangent lines of the two branches with its action on $s^n$ gives $n\equiv1\bmod r_0$ if the node lies on this elliptic curve and $n\equiv0\bmod r_0$ otherwise. Since the exponents $n$ sum to $\ord_q\delta_1\le2$ and $r_0\ge3$, every node has $n=1$ and lies on this elliptic curve. This proves~\textup{(2)}.
\end{proof}

\begin{proposition}\label{prop:sixfold-hyperelliptic-bridge}
Let $f\colon X\to\PP^3$ be the fibration of Proposition~\ref{thm:smith}. The geometric generic fiber of $\mathcal A$, with its principal polarization, is the Jacobian of a smooth nonhyperelliptic curve of genus three.
\end{proposition}
\begin{proof}
By Lemma~\ref{lem:irreducible}, the geometric generic fiber of $\mathcal A$ is the Jacobian of a smooth genus-three curve. Suppose that the curve is hyperelliptic. By~\cite[Theorem~1.3.1(i)]{LachaudRitzenthalerZykin}, it descends to a curve $C_\eta$ over the generic point $\eta$ whose Jacobian is isomorphic to the principally polarized generic fiber of $\mathcal A$.

Let $I=\PP(\Omega^1_{\PP^3})\subset\PP^3\times(\PP^3)^\vee$ be the incidence variety and let $I_Q=I\cap(\PP^3\times Q)$, where $Q$ is the quadric of Lemma~\ref{lem:sixfold-canonical-conics}\textup{(1)}. Over the generic conic $Z$, the direct image of the structure sheaf of the double cover is $\OO_Z\oplus M^{-1}$. The double cover formula and adjunction give
\[
  M=\OO_I(1,1)|_Z\otimes\omega_Z^{-1}=\OO_I(0,2)|_Z,
  \qquad
  \omega_{I_Q/\PP^3}=\OO_I(1,-1)|_{I_Q}.
\]
The branch section of the double cover is therefore a rational section of $\OO_I(0,4)|_{I_Q}$. Over the smooth locus and at a general point of type~$\mathrm I$, the canonical map of the stable family is a finite flat double cover of the smooth family of conics. Hence the branch section is regular there.

Suppose $r_i=2$ and the conic is smooth. After the base change $t=s^{r_0}$, choose a coordinate $x$ with three branch points at $x=s^2u_j$ and the other five away from zero, as in the proof of Lemma~\ref{lem:sixfold-stable-conic} for $\delta_1$.

Write $y^2=f(x)$ and $\eta_j=x^j\,dx/y$. A basis of $E_{\mathrm{st}}$ is $(s\eta_0,\eta_1,\eta_2)$, and a basis of the pullback of $\mathcal E_0$ is $(X,Y,Z)=(\eta_0,\eta_1,\eta_2)$. The canonical conic has equation $XZ=Y^2$. With $w=y\eta_0^2$ and $d(Y/X)/(w/X^2)=X$, we have
\[
  w^2=X^4f(Y/X).
\]
The coefficients of $f$ are integral. For $4\le j\le8$, the relation $XZ=Y^2$ gives $X^4(Y/X)^j=Y^{8-j}Z^{j-4}$. Thus the branch section is regular along $t=0$ by faithful flatness of the base change $t=s^{r_0}$.

Suppose the conic is singular. By Lemma~\ref{lem:sixfold-canonical-conics}\textup{(2)}, after the base change $t=s^4$, the automorphism induced by $s\mapsto\zeta_4s$ fixes both end components pointwise. The six branch points arising from the two end components are therefore defined over $\C((t))$. Choose a coordinate $x$ on the generic conic over this field sending two of the three branch points from the first component to $0$ and $t$, and one from the last component to $\infty$. The quotient of the stable family by the hyperelliptic involution has local equation $uv=s^2$ at each of the two nodes. The three roots corresponding to the first component are divisible by $s^4$. The two roots corresponding to the middle component vanish to order two at $s=0$. Of the three branch points corresponding to the last component, one is at $\infty$ and the other two have distinct nonzero limits.

A quadratic twist by an element of odd $t$-valuation gives eigenvalue $-1$ on the holomorphic differentials of the first and last components, which is impossible. Thus we may write
\[
  y^2=f(x)=A(x)(x^2+bx+c)B(x)=\sum_{j=0}^7 f_j x^j,
\]
with $A$ a monic cubic in $(t,x)^3$, $b,c\in t\C[[t]]$, and $B$ integral with $B(0)$ a unit. The $s$-orders of $x$ and $y$ on the three components are $(4,2,0)$ and $(8,5,0)$, respectively. A basis of $E_{\mathrm{st}}$ is $(s^4\eta_0,s\eta_1,\eta_2)$.

By Lemma~\ref{lem:hodge-extension}, a basis of $\mathcal E_0$ is $(X,Y,Z)=(t\eta_0,\eta_1,\eta_2)$, and $XZ=tY^2$. With the same normalization of $w=y\eta_0^2$, the identities $x=tY/X=Z/Y$ give
\[
  w^2=\sum_{j=0}^4\frac{f_j}{t^{4-j}}X^{4-j}Y^j
        +\sum_{j=5}^7 f_jY^{8-j}Z^{j-4}.
\]
Since $f\in(t,x)^4$, all coefficients in this equation are integral. Moreover, $f(x)\equiv x^5B(x)\bmod t$, so $f_4\in(t)$ and the branch section vanishes at the node $X=Z=0$.

The variety $I_Q$ is a $\PP^2$-bundle over the normal quadric $Q$, and every fiber of $I_Q\to\PP^3$ is of pure dimension one. The branch section therefore extends over $I_Q$ and comes from a section of $\OO_Q(4)$.

If $Q$ is smooth, the tangent plane at a general point $p\in Q$ intersects $Q$ in two distinct lines meeting at $p$. By the preceding calculation, the branch section vanishes at $p$. Thus it vanishes identically on $Q$, a contradiction to the smoothness of the generic double cover.

If $Q$ is a cone, a plane section is singular if and only if the plane contains the vertex of $Q$. The determinant divisor is therefore supported on a plane in $\PP^3$. Since it has degree two, it is twice this plane, a contradiction to its reducedness.
\end{proof}

\section{The Quartic K3 Surface and the Proof of the Main Theorem}\label{sec:quartic}

\subsection{Descent of the generic curve}

We now descend the nonhyperelliptic curve of Proposition~\ref{prop:sixfold-hyperelliptic-bridge} from the geometric generic point $\bar\eta$ to the generic point $\eta$ of $\PP^3$.

\begin{proposition}\label{prop:sixfold-principal-jacobian-descent}
Let $f\colon X\to\PP^3$ be the fibration of Proposition~\ref{thm:smith}. There is a smooth nonhyperelliptic curve $C_\eta$ over the generic point $\eta$ of $\PP^3$ such that $\mathcal A_\eta\simeq\operatorname{Jac}(C_\eta)$ as principally polarized abelian varieties.
\end{proposition}
\begin{proof}
Let $\lambda$ be the line bundle on $\PP^3$ whose restriction to the open set $B'$ (defined before Lemma~\ref{lem:rank}) is the determinant of the canonical Hodge extension. For a general line $L$, we have $\lambda|_L=\det\mathcal E_0\simeq\OO_L(4)$ by Lemma~\ref{lem:hodge-extension}, so $\lambda\simeq\OO_{\PP^3}(4)$. By Proposition~\ref{prop:sixfold-hyperelliptic-bridge}, the geometric generic curve is nonhyperelliptic, so $\chi_{18}$ defines a nonzero rational section of $\lambda^{18}\simeq\OO_{\PP^3}(72)$.

At a point $p_i$ of type~$\mathrm I$, we have $k_i=w_i=1$ by the proof of Lemma~\ref{lem:type-i-rulings}, so $\ord_{p_i}(\chi_{18}|_L)\ge2=2w_i$ by~\cite[Section~3, (3)]{CleryFaberVanDerGeerGenusThree}.

At a point $p_i$ with $r_i=2$, take the local cover $g$ given by $t=s^{r_0}$. The special fiber after good reduction has the product principal polarization. As in the proof of Proposition~\ref{prop:sixfold-genus-three-ramification}, $g^*\chi_{18}$ vanishes to order at least six at $s=0$ as a section of $(\det\mathcal E')^{18}$. By Lemma~\ref{lem:hodge-extension}, the inclusion $\det\mathcal E'\hookrightarrow g^*\lambda$ is given locally by multiplication by $s$. Hence
\[
  r_0\ord_{p_i}(\chi_{18}|_L)\ge6+18=24=2r_0w_i.
\]

Since $\chi_{18}$ is regular on $L^\circ$ and $2\sum_i w_i=2W_1=72=\deg(\lambda^{18}|_L)$ by~\eqref{eq:W1-saturation}, we have
\begin{equation}\label{eq:chi18-div}
  \operatorname{div}(\chi_{18}|_L)=2\sum_i w_i p_i.
\end{equation}
Let $\omega$ be a nonzero rational section of $\lambda$. Since a general line meets every component of $\operatorname{div}(\chi_{18})$ transversely, \eqref{eq:chi18-div} implies that all zeros and poles of $\chi_{18}/\omega^{18}$ have even order. Hence $\chi_{18}/\omega^{18}$ is a square in the function field of $\PP^3$. Choose a finitely generated subfield over which the principally polarized abelian variety and $\omega$ are defined and in which $\chi_{18}/\omega^{18}$ is a square. Since this subfield embeds in $\C$, we obtain a curve over it by~\cite[Theorem~1.3.3(iii)]{LachaudRitzenthalerZykin}. Extension of scalars gives the curve $C_\eta$.
\end{proof}

\subsection{Construction of the quartic surface}

We use the cohomology of the hyperplane sections to identify the surface defined by the canonical quartic.

\begin{lemma}\label{lem:sixfold-rank23-incidence-period}
Let $f\colon X\to\PP^3$ be the fibration of Proposition~\ref{thm:smith}. Let $S$ be a normal projective surface with $\omega_S\simeq\OO_S$ and $H^1(S,\OO_S)=0$, equipped with a finite morphism to $(\PP^3)^\vee$. Suppose that $f$ and the family of hyperplane sections of $S$ induce isomorphic rational variations of Hodge structure in degree one over a dense open subset $U_0\subset\PP^3$. Then the minimal resolution $\widetilde S$ of $S$ is a K3 surface of Picard number one.
\end{lemma}
\begin{proof}
Let $V_\Q$ be the common rational variation of Hodge structure in degree one on $U_0$, and write $X_{U_0}=f^{-1}(U_0)$. The rational transcendental Hodge structure $T(X)=\NS(X)^\perp_\Q$ is simple of K3 type and has rank $21$. The restriction map $H^2(X,\Q)\to H^2(X_{U_0},\Q)$ is injective on $T(X)$ since its kernel is spanned by the classes of divisors in $X\setminus X_{U_0}$. For each smooth fiber $F$ of $f$, the restriction map $T(X)\to H^2(F,\Q)$ is zero since $T(X)$ is simple and the symplectic form vanishes on $F$.

Since $W_2 H^2(U_0,\Q)$ is the image of $H^2(\PP^3,\Q)$ and hence of Tate type, the Leray filtration for $X_{U_0}\to U_0$ gives an embedding of Hodge structures
\[
  T(X)\hookrightarrow W_2 H^1(U_0,V_\Q).
\]

Let $\widetilde{C}\to\widetilde{S}$ be the pullback of the incidence $\PP^2$-bundle over $(\PP^3)^\vee$. By~\cite[(5) and Theorem~2.8.1]{deCataldoMiglioriniHodge} applied to the projection $\widetilde{C}\to\PP^3$, $IH^1(\PP^3,V_\Q)$ is a direct summand of the Hodge structure $H^2(\widetilde{C},\Q)$. By~\cite[Theorem~3.5]{PetersLowestWeights}, the image of $IH^1(\PP^3, V_\Q) \to H^1(U_0, V_\Q)$ equals $W_2 H^1(U_0, V_\Q)$. By semisimplicity of polarizable pure Hodge structures and the projective bundle formula for $\widetilde{C} \to \widetilde{S}$, we obtain a Hodge embedding $T(X) \hookrightarrow T(\widetilde{S})$.

Thus $\widetilde S$ carries a nonzero holomorphic two-form. Since $S$ is normal and $\omega_S\simeq\OO_S$, its restriction to $S_{\mathrm{reg}}$ extends to a generator of $\omega_S$. The pullback of this generator to $\widetilde{S}$ is regular, so $S$ has at worst canonical singularities. In particular, its singularities are rational and its minimal resolution is crepant. Therefore $\omega_{\widetilde{S}} \simeq \OO_{\widetilde{S}}$ and $H^1(\widetilde{S},\OO_{\widetilde{S}}) = 0$, so $\widetilde{S}$ is a K3 surface. Since $\rk T(\widetilde{S}) \ge \rk T(X) = 21$, we conclude that $\rho(\widetilde{S}) = 1$.
\end{proof}

\begin{proposition}\label{prop:sixfold-quartic-surface}
Let $f\colon X\to\PP^3$ be the fibration of Proposition~\ref{thm:smith}. There is a smooth quartic K3 surface $S\subset(\PP^3)^\vee$ of Picard number one whose generic hyperplane section is isomorphic to the curve $C_\eta$ of Proposition~\ref{prop:sixfold-principal-jacobian-descent}.
\end{proposition}
\begin{proof}
By~\cite[Proposition~10.1 and Example~11.4]{CleryFaberVanDerGeerGenusThree}, the canonical plane model of $C_\eta$ is defined by the quartic
\[
  F=\frac{\chi_{4,0,8}}{\chi_9}\in
  \bigl(\Sym^4 T_{\PP^3}\otimes(\det T_{\PP^3})^{-1}\bigr)_\eta,
  \qquad \chi_9^2=\chi_{18}.
\]
To show that $F$ is regular on $\PP^3$, it suffices to check this on a general line $L\subset\PP^3$. By Lemma~\ref{lem:hodge-extension}, we have $\mathcal E_0\simeq T_{\PP^3}|_L$. On $L^\circ$, $\chi_{4,0,8}$ is holomorphic and $\chi_9$ is nowhere zero by~\eqref{eq:chi18-div}. At a point $p_i$ of type~$\mathrm I$, the period map meets the toroidal boundary, where $\chi_{4,0,8}$ vanishes~\cite[Lemma~7.7]{CleryFaberVanDerGeerGenusThree}. Since $\chi_9$ vanishes to order one at $p_i$ by~\eqref{eq:chi18-div}, $F$ is regular there.

At a point $p_i$ with $r_i=2$, take the local cover $g$ given by $t=s^{r_0}$. With respect to a local basis of $\mathcal E'$, we have
\[
  \ord_s(g^*\chi_{4,0,8})\ge2,\qquad \ord_s(g^*\chi_9)=r_0w_i-9=3.
\]
The inequality follows from~\cite[Lemma~7.7]{CleryFaberVanDerGeerGenusThree} since the special fiber after good reduction has the product principal polarization. The equality follows from~\eqref{eq:chi18-div} and Lemma~\ref{lem:hodge-extension}. Thus $\ord_s(g^*F)\ge-1$ in $\Sym^4\mathcal E'\otimes(\det\mathcal E')^{-1}$.

By Lemma~\ref{lem:hodge-extension}, we may choose a local basis $e_1,e_2,e_3$ of $g^*\mathcal E_0$ such that $se_1,e_2,e_3$ form a basis of $\mathcal E'$. Writing $g^*F$ in the basis $e_1,e_2,e_3$ multiplies the coefficient of each monomial of $e_1$-degree $j$ by $s^{j-1}$. Hence
\[
  r_0\ord_{p_i}(F)\ge -1-1=-2.
\]
Since $r_0\ge3$, we have $\ord_{p_i}(F)\ge0$.

It follows that $F$ extends to a section of $\Sym^4 T_{\PP^3}(-4)$. The Euler sequence identifies its space of global sections with $H^0((\PP^3)^\vee,\OO_{(\PP^3)^\vee}(4))$ by restriction of quartic equations to the planes parametrized by $\PP^3$. Let $S$ be the corresponding quartic surface. Its general plane section is smooth and integral, so $S$ is integral with at most isolated singularities, hence normal. Adjunction and the hypersurface exact sequence give
\[
  \omega_S\simeq\OO_S,\qquad H^1(S,\OO_S)=0.
\]

By the isomorphism $\mathcal A_\eta\simeq\operatorname{Jac}(C_\eta)$ of Proposition~\ref{prop:sixfold-principal-jacobian-descent}, $f$ and the family of hyperplane sections of $S$ induce isomorphic rational variations of Hodge structure in degree one over a dense open subset of $\PP^3$. By Lemma~\ref{lem:sixfold-rank23-incidence-period}, the minimal resolution $\widetilde S$ of $S$ is a K3 surface of Picard number one. Every exceptional curve has zero intersection with the pullback of the hyperplane class, whose square is four. Since $\rho(\widetilde S)=1$, there are no exceptional curves. Thus $S$ is smooth. The hyperplane class is primitive since the K3 lattice is even, so it generates $\Pic(S)$.
\end{proof}

\subsection{The generic torsor}
In this subsection, we use \'etale cohomology unless otherwise specified.

Let $(S,h)$ be the quartic K3 surface of Proposition~\ref{prop:sixfold-quartic-surface}, with $h=\OO_S(1)$, and identify $\PP^3$ with the complete linear system $|h|$. Every curve in $|h|$ is integral because $\Pic(S)=\Z h$. Let $p\colon C\to\PP^3$ be the universal family of hyperplane sections of $S$ and write $p_U\colon C_U\to U$ for its restriction to an open subset $U\subset\PP^3$. The projection $C\to S$ is a $\PP^2$-bundle.

Write $\mathcal P=R^1p_*\mathbb G_m$ and $J=\Pic^0(C/\PP^3)$, the relative Picard group and relative Jacobian, respectively. The group $H^1(\eta,J_\eta)$ classifies $J_\eta$-torsors up to isomorphism.

For a smooth complex variety $Z$, write $\Br(Z)=H^2(Z,\mathbb G_m)_{\mathrm{tors}}$ for its cohomological Brauer group. In view of~\cite[(5.7)]{HuybrechtsMatteiTateShaK3}, we define the Tate--\v{S}afarevi\v{c} group of $(S,h)$ by
\[
  \Sha(S,h):=H^1(\PP^3,J).
\]
Thus a class in $\Sha(S,h)$ represents a $J$-torsor over $\PP^3$, a family with a simply transitive $J$-action and \'etale-local sections. Restricting the torsor to $\eta$ gives the map $\Sha(S,h)\to H^1(\eta,J_\eta)$.

The map $\Sha(S,h)\to\Br(S)$ is induced by the degree sequence
\[
  0\longrightarrow J\longrightarrow\mathcal P\xrightarrow{\deg}\Z\longrightarrow0
\]
and the Leray identification $H^1(\PP^3,\mathcal P)\simeq\Br(C)\simeq\Br(S)$~\cite[(5.7)]{HuybrechtsMatteiTateShaK3}. Its kernel is $\Z/4\Z$ since $h\cdot\Pic(S)=4\Z$.

\begin{lemma}\label{lem:sixfold-torsor-restriction}
Let $f\colon X\to\PP^3$ be the fibration of Proposition~\ref{thm:smith}. Its generic fiber is a $J_\eta$-torsor whose class lies in the image of $\Sha(S,h)\to H^1(\eta,J_\eta)$.
\end{lemma}
\begin{proof}
The generic fiber $X_\eta$ is a torsor under $\mathcal A_\eta$, which Propositions~\ref{prop:sixfold-principal-jacobian-descent} and~\ref{prop:sixfold-quartic-surface} identify with $J_\eta=\Pic^0(C_\eta)$. The general fibers over the discriminant components are reduced, so there is an open subset $U\subset\PP^3$ with complement of codimension at least two over which every fiber of $f$ contains a smooth point.

By~\cite[Theorem~1.2]{KimNeron}, $X_\eta$ extends from $\eta$ to an \'etale torsor over $U$ under the N\'eron model of $J_\eta$. Since every curve in $|h|$ is integral, $J|_U$ is the N\'eron model of $J_\eta$ over $U$ by~\cite[Proposition~5.6]{HuybrechtsMatteiTateShaK3}. It remains to show that the resulting class in $H^1(U,J|_U)$ comes from $H^1(\PP^3,J)$.

Since $p$ has one-dimensional fibers, $C\setminus C_U$ has codimension at least two in $C$. The projective bundle formula and purity~\cite[Theorem~1.1]{CesnaviciusPurity} give
\[
  \Br(S)\xrightarrow{\ \sim\ }\Br(C)\xrightarrow{\ \sim\ }\Br(C_U).
\]
In particular $\Br(C_U)$ is divisible, since the Brauer group of a complex K3 surface is divisible.

We claim that $p_U^*\colon H^3(U,\mathbb G_m)\to H^3(C_U,\mathbb G_m)$ is injective. The K3 lattice is unimodular and $h$ is primitive, so there exists $\beta\in H^2(S,\Z)$ with $\beta\cdot h=1$. Write $\widetilde\beta$ for its pullback to $C_U$. Since $\widetilde\beta$ has degree one on a smooth fiber, $(p_U)_*\widetilde\beta=1$. For each $r>0$, comparison with singular cohomology and the projection formula give
\[
  (p_U)_*(\widetilde\beta\smile p_U^*x)=x,\qquad x\in H^3(U,\mu_r),
\]
where we identify the sheaf $\mu_r$ of $r$th roots of unity with $\Z/r\Z$ over $\C$ and reduce $\widetilde\beta$ modulo $r$. Thus $p_U^*$ is injective on $H^3(U,\mu_r)$.

The Kummer sequence gives a surjection $H^3(U,\mu_r)\twoheadrightarrow H^3(U,\mathbb G_m)[r]$ and, since $\Br(C_U)$ is divisible, an isomorphism $H^3(C_U,\mu_r)\simeq H^3(C_U,\mathbb G_m)[r]$. Hence $p_U^*$ is injective on $H^3(U,\mathbb G_m)[r]$ for every $r>0$. This gives injectivity on $H^3(U,\mathbb G_m)$, which is torsion~\cite[Proposition~1.4]{GrothendieckBrauerII}.

The fibers of $p_U$ are geometrically integral, so $(p_U)_*\mathbb G_m=\mathbb G_m$. The Leray spectral sequence gives the exact sequence
\[
  F^1\Br(C_U)\longrightarrow H^1(U,\mathcal P|_U)\xrightarrow{d_2}H^3(U,\mathbb G_m),
\]
where $F^1$ is from the Leray filtration. The image of $d_2$ lies in the kernel of $p_U^*$, which is zero. The Leray identification over $\PP^3$ and the isomorphism $\Br(C)\to\Br(C_U)$ now give a lift of every class in $H^1(U,\mathcal P|_U)$ to $H^1(\PP^3,\mathcal P)$.

Let $a\in H^1(U,J|_U)$. Lift its image in $H^1(U,\mathcal P|_U)$ to $H^1(\PP^3,\mathcal P)$ and then to $H^1(\PP^3,J)$ by~\cite[(5.7)]{HuybrechtsMatteiTateShaK3}. The difference between $a$ and the restriction of this lift is in the image of the connecting homomorphism $\Z\to H^1(U,J|_U)$ of the degree sequence. The connecting homomorphisms commute with restriction from $\PP^3$ to $U$, so the difference also lifts. Taking $a$ to be the class of the torsor over $U$ extending $X_\eta$ and restricting to $\eta$ proves the assertion. 
\end{proof}

\begin{lemma}\label{lem:sixfold-twisted-model}
Every $J_\eta$-torsor in the image of $\Sha(S,h)\to H^1(\eta,J_\eta)$ is the generic fiber of a projective IHS sixfold of $K3^{[3]}$ type over $\PP^3$.
\end{lemma}
\begin{proof}
Let $\alpha\in\Sha(S,h)$ and let $\bar\alpha$ be its image in $\Br(S)$. By~\cite[\S3.1 and (4.3)]{HuybrechtsMatteiTateShaK3}, the image of $\alpha$ in $H^1(\eta,J_\eta)$ is represented by the $J_\eta$-torsor $\Pic^0_\alpha(C_\eta)$ of twisted line bundles of degree zero on $C_\eta$.

Pushing these line bundles forward along $C_\eta\hookrightarrow S\times_{\C}\eta$ gives pure one-dimensional $\bar\alpha$-twisted sheaves. Write $v=(0,h,s)$ for their common twisted Mukai vector. The moduli space $M_\alpha$ of~\cite[(4.1) and Lemma~5.3]{HuybrechtsMatteiTateShaK3} parametrizes stable $\bar\alpha$-twisted sheaves on $S$ with Mukai vector $v$. Since every curve in $|h|$ is integral, any pure one-dimensional $\bar\alpha$-twisted sheaf with Mukai vector $v$ has rank one on its support and is therefore Gieseker stable.

The support morphism $M_\alpha\to |h|\simeq\PP^3$ sends $[\mathcal F]$ to $\operatorname{Supp}(\mathcal F)$. On the generic smooth curve the sheaves are twisted line bundles, so the generic fiber is $\Pic^0_\alpha(C_\eta)$.

The vector $v$ is primitive because $h$ is primitive. The Mukai pairing gives $v^2=h^2=4$. By~\cite[Remark~2.14 and Theorem~3.6]{BayerMacriMMP}, $M_\alpha$ is a smooth projective IHS manifold of dimension $v^2+2=6$ and is deformation equivalent to $S^{[3]}$.
\end{proof}

\begin{proof}[Proof of Theorem~\ref{thm:main}]
Choose $\ell$ as in Lemma~\ref{lem:smith-choice}\textup{(1)}. After deformation, we may assume that $X$ carries the Lagrangian fibration $f\colon X\to\PP^3$ of Proposition~\ref{thm:smith}. By Lemma~\ref{lem:sixfold-torsor-restriction}, the class of $X_\eta$ in $H^1(\eta,J_\eta)$ is the image of some $\alpha\in\Sha(S,h)$. By Lemma~\ref{lem:sixfold-twisted-model}, $X_\eta$ is isomorphic to the generic fiber of $M_\alpha\to\PP^3$, where $M_\alpha$ is of $K3^{[3]}$ type. Thus $X$ is birational to $M_\alpha$ and hence deformation equivalent to it~\cite[Theorem~4.6]{HuybrechtsBasic}.
\end{proof}

\renewcommand{\bibliofont}{\small}


\begin{thebibliography}{EFGMS25}
\raggedright

\bibitem[BS26a]{BakkerSchnellHwang}
B.~Bakker and C.~Schnell,
\emph{A Hodge-theoretic proof of Hwang's theorem on base manifolds of Lagrangian fibrations},
Ann. Inst. Fourier (Grenoble) (2026), published online 26 March 2026, 40~pp.

\bibitem[BM14]{BayerMacriMMP}
A.~Bayer and E.~Macr\`i,
\emph{MMP for moduli of sheaves on K3s via wall-crossing: nef and movable cones, Lagrangian fibrations},
Invent. Math. \textbf{198} (2014), 505--590.

\bibitem[Bea83]{Beauville83}
A.~Beauville,
\emph{Vari\'et\'es k\"ahl\'eriennes dont la premi\`ere classe de Chern est nulle},
J. Differential Geom. \textbf{18} (1983), no.~4, 755--782.

\bibitem[Bea11]{Beauville}
A.~Beauville,
\emph{Holomorphic symplectic geometry: a problem list}, in
\emph{Complex and Differential Geometry}, W.~Ebeling, K.~Hulek, and K.~Smoczyk (eds.),
Springer Proc. Math., Vol.~8, Springer, Heidelberg, 2011, 49--63.

\bibitem[BS26b]{BS}
T.~Beckmann and J.~Song,
\emph{Second Chern class and Fujiki constants of hyperk\"ahler manifolds},
Beitr. Algebra Geom. (2026), published online 18 September 2026.

\bibitem[\v{C}es19]{CesnaviciusPurity}
K.~\v{C}esnavi\v{c}ius,
\emph{Purity for the Brauer group},
Duke Math. J. \textbf{168} (2019), no.~8, 1461--1486.

\bibitem[CFvdG20]{CleryFaberVanDerGeerGenusThree}
F.~Cl\'ery, C.~Faber, and G.~van~der~Geer,
\emph{Concomitants of ternary quartics and vector-valued Siegel and Teichm\"uller modular forms of genus three},
Selecta Math. (N.S.) \textbf{26} (2020), Article~55.

\bibitem[Cor07]{CornalbaHyperellipticPic}
M.~Cornalba,
\emph{The Picard group of the moduli stack of stable hyperelliptic curves},
Rend. Lincei Mat. Appl. \textbf{18} (2007), 109--115.

\bibitem[CH88]{CornalbaHarris}
M.~Cornalba and J.~Harris,
\emph{Divisor classes associated to families of stable varieties, with applications to the moduli space of curves},
Ann. Sci. \'Ec. Norm. Sup\'er. (4) \textbf{21} (1988), 455--475.

\bibitem[DHMV24]{DHMV}
O.~Debarre, D.~Huybrechts, E.~Macr\`i, and C.~Voisin,
\emph{Computing Riemann--Roch polynomials and classifying hyper-K\"ahler fourfolds},
J. Amer. Math. Soc. \textbf{37} (2024), no.~1, 151--185.

\bibitem[dCM09]{deCataldoMiglioriniHodge}
M.~A.~A.~de~Cataldo and L.~Migliorini,
\emph{Hodge-theoretic aspects of the decomposition theorem},
in \emph{Algebraic Geometry---Seattle 2005. Part 2}, Proc. Sympos. Pure Math. \textbf{80}, Amer. Math. Soc., Providence, RI, 2009, 489--504.

\bibitem[DM69]{DeligneMumfordIrreducibility}
P.~Deligne and D.~Mumford,
\emph{The irreducibility of the space of curves of given genus},
Publ. Math. Inst. Hautes \'Etudes Sci. \textbf{36} (1969), 75--109.

\bibitem[Ehr25]{EhrhardDiscriminant}
J.~Ehrhard,
\emph{Degree Formula for the Discriminant Divisor of Lagrangian Fibrations of Irreducible Symplectic Manifolds},
doctoral dissertation, Johannes Gutenberg University Mainz, 2025.

\bibitem[EM26]{EngelMauriSYZ}
P.~Engel and M.~Mauri,
\emph{Hyperk\"ahler SYZ conjecture},
preprint (2026).
\href{https://arxiv.org/abs/2610.12277}{arXiv:2610.12277}.

\bibitem[FWWZ26]{FWWZSixfold}
J.~Fu, B.~Wang, S.~Wang, and Z.~Zheng,
\emph{A Sharp Bound for the Second Betti Number of Hyperk\"ahler Sixfolds},
preprint (2026).
\href{https://arxiv.org/abs/2610.15803v1}{arXiv:2610.15803v1}.

\bibitem[FWZ26a]{FWZ}
J.~Fu, S.~Wang, and Z.~Zheng,
\emph{A Linear Bound for the Second Betti Number of Hyperk\"ahler Manifolds},
preprint (2026).
\href{https://arxiv.org/abs/2611.39840v1}{arXiv:2611.39840v1}.

\bibitem[FWZ26b]{Fourfold}
J.~Fu, S.~Wang, and Z.~Zheng,
\emph{Hyperk\"ahler Fourfolds with $b_2=23$ Are of $K3^{[2]}$ Type},
preprint (2026).
\href{https://arxiv.org/abs/2612.04197}{arXiv:2612.04197}.

\bibitem[Gro66]{GrothendieckBrauerII}
A.~Grothendieck,
\emph{Le groupe de Brauer II. Th\'eories cohomologiques},
S\'eminaire Bourbaki, Vol.~9, Exp.~297 (1966), 287--307.

\bibitem[Gua01]{Guan}
D.~Guan,
\emph{On the Betti numbers of irreducible compact hyperk\"ahler manifolds of complex dimension four},
Math. Res. Lett. \textbf{8} (2001), 663--669.

\bibitem[Huy99]{HuybrechtsBasic}
D.~Huybrechts,
\emph{Compact hyperk\"ahler manifolds: basic results},
Invent. Math. \textbf{135} (1999), 63--113.

\bibitem[HM25]{HuybrechtsMatteiTateShaK3}
D.~Huybrechts and D.~Mattei,
\emph{The Tate--\v{S}afarevi\v{c} group of a polarised K3 surface},
preprint (2025).
\href{https://arxiv.org/abs/2507.22703}{arXiv:2507.22703}.

\bibitem[Kim24]{KimNeron}
Y.-J.~Kim,
\emph{The N\'eron model of a higher-dimensional Lagrangian fibration},
preprint (2024).
\href{https://arxiv.org/abs/2410.21193}{arXiv:2410.21193}.

\bibitem[Kim26a]{KimKodaira}
Y.-J.~Kim,
\emph{Kodaira-type classification of singular fibers of some minimal abelian fibrations},
preprint (2026).
\href{https://arxiv.org/abs/2603.02347v1}{arXiv:2603.02347v1}.

\bibitem[Kim26b]{KimBases}
Y.-J.~Kim,
\emph{Note on OpenAI's proof of the base of Lagrangian fibrations},
preprint (2026).
\href{https://arxiv.org/abs/2611.29056}{arXiv:2611.29056}.

\bibitem[LRZ10]{LachaudRitzenthalerZykin}
G.~Lachaud, C.~Ritzenthaler, and A.~Zykin,
\emph{Jacobians among abelian threefolds: a formula of Klein and a question of Serre},
Math. Res. Lett. \textbf{17} (2010), 323--333.

\bibitem[Liu26a]{Liu}
Z.~Liu,
\emph{Smoothness criterion for Fano orbifolds and bases of Lagrangian fibrations},
preprint (2026).
\href{https://arxiv.org/abs/2610.20496v2}{arXiv:2610.20496v2}.

\bibitem[Liu26b]{LiuFinite}
Z.~Liu,
\emph{Local structure of finite morphisms from smooth varieties},
preprint (2026).
\href{https://arxiv.org/abs/2612.27890}{arXiv:2612.27890}.

\bibitem[OA26]{OAIProjectiveBases}
OpenAI,
\emph{Projective-space bases of Lagrangian fibrations},
preprint (September 2026).
\href{https://github.com/openai/math/blob/main/preprints/Projective-Space-Bases-of-Lagrangian-Fibrations-September-23-2026/main.pdf}{OpenAI Math Release}.

\bibitem[PS12]{PetersLowestWeights}
C.~Peters and M.~Saito,
\emph{Lowest weights in cohomology of variations of Hodge structure},
Nagoya Math. J. \textbf{206} (2012), 1--24.

\bibitem[Saw08]{SawonDiscriminant}
J.~Sawon,
\emph{On the discriminant locus of a Lagrangian fibration},
Math. Ann. \textbf{341} (2008), no.~1, 201--221.

\bibitem[Saw15]{SawonJacobiansII}
J.~Sawon,
\emph{On Lagrangian fibrations by Jacobians II},
Commun. Contemp. Math. \textbf{17} (2015), Article~1450046.

\bibitem[vdGK24]{GeerKouvidakisHodge}
G.~van~der~Geer and A.~Kouvidakis,
\emph{Effective divisors on projectivized Hodge bundles and modular forms},
Math. Nachr. \textbf{297} (2024), 1142--1170.

\bibitem[Xu26]{Xu}
Z.~Xu,
\emph{Finite covers and quotient singularities},
preprint (2026).
\href{https://arxiv.org/abs/2612.24504}{arXiv:2612.24504}.

\end{thebibliography}
\end{document}